\documentclass[11pt,a4paper]{neutral}

\usepackage{neutral-macros}

\newcommand{\F}{\mathcal{F}}

\begin{document}

\title{Self-inhibiting Bernoulli trials: when does dependence increase information?}

\author[1]{L. Sickert Karam}
\author[1]{R. M. Castro}
\author[2]{F. Gao}
\affil[1]{Department of Mathematics and Computer Science \& Eindhoven Artificial Intelligence Systems Institute (EAISI), Eindhoven University of Technology, PO Box 513, 5600 MB Eindhoven, the Netherlands\protect\linebreak \protect\href{mailto:l.sickert.karam@tue.nl}{l.sickert.karam@tue.nl}, \protect\href{mailto:rmcastro@tue.nl}{rmcastro@tue.nl}}
\affil[2]{School of Mathematics and Statistics, University College Dublin, Science Centre North, Belfield, Dublin 4, Ireland\protect\linebreak \protect\href{mailto:fengnan.gao@ucd.ie}{fengnan.gao@ucd.ie}}

\maketitle

\begin{abstract}
Independent trials are conventionally regarded as being maximally informative. We study a simple model in which this fails: Bernoulli trials in which each outcome inhibits the same outcome in later trials, multiplying its odds by a fixed $\gamma \in (0,1]$, where $\gamma = 1$ corresponds to independence. For known $\gamma$, the maximum likelihood estimator of the success probability $p$ is consistent, asymptotically normal and efficient. For any $p \neq 1/2$, its asymptotic variance is less than under independence for weak inhibition, i.e. once $\gamma<1$ exceeds an explicit threshold, a phenomenon we call \textit{superinformation}. The asymptotic variance decreases further as $\gamma \uparrow 1$, appearing paradoxical since $\gamma=1$ is the independent case. The explanation for this lies in a delicate trade-off. A trial is most informative about its log-odds when it is a fair coin toss, so independent trials pay a penalty for the distance of $p$ from $1/2$. Inhibition removes this penalty by centring the conditional success probabilities at $1/2$, at the price of fluctuations. Superinformation occurs precisely when the stationary variance of these fluctuations is less than the removed penalty.
\begin{keywords}
  Bernoulli trials, Fisher information, maximum likelihood estimation, sequential processes
\end{keywords}
\end{abstract}

\section{Introduction and motivation}\label{sec:intro}

We consider statistical inference in a simple setting, where a sequence of dependent Bernoulli trials is observed. This stochastic process is described by parameters $p$ and $\gamma$, modulating the success probability and the dependency structure, respectively. We are interested in estimating these parameters from data and characterizing the properties of the corresponding estimators. The setting we consider is motivated by the problem of statistical inference of certain spatial point process models with inhomogeneous intensities and interaction, and the difficulties of decoupling the two effects \citep{Sickert_2026}. The parametric Bernoulli model's simplicity allows us to show the maximum likelihood estimator for $p$ is consistent, asymptotically normal and efficient. However, the estimator's performance changes as a function of $\gamma$ in an intriguing way, and this phenomenon ultimately drove the research presented here. Our goal is to both showcase and characterize this phenomenon, and to explain it intuitively.

\section{Bernoulli trials with multiplicative inhibition}\label{sec:setting}

The stochastic process we construct can be best described via an urn model. Consider two initially empty urns. The process is indexed by discrete time, and each round one ball is added to an urn selected at random (so that in total $i$ balls lie in the urns after $i$ rounds). However, the probability of selecting an urn is inhibited by its relative occupancy. If an urn is very full relative to the other, it becomes more likely that the next ball is added to the other urn. Formally, let urn $0$ and urn $1$ be the two urns, and let $(X_1, \dots, X_n) \in \{0, 1\}^n$ be a sequence of dependent Bernoulli trials, where $X_i$ denotes the urn in which the $i$th ball is placed. Let $\gamma \in (0, 1)$ be a parameter controlling the inhibition, and let $p \in (0,1)$ determine the probability of the first ball landing in urn $1$. Define the conditional distribution of each trial given the previous outcomes as 
\begin{align*}
  X_1 &\sim \text{Ber}(p_1), \quad p_1 = p \in (0,1);\\
  X_2 | X_1 &\sim \text{Ber}(p_2), \quad p_2 = \frac{p \gamma^{X_1}}{p\gamma^{X_1} + (1-p)\gamma^{1-X_1}}; \\
  \vdots \\
  X_n | (X_1, \dots, X_{n-1}) &\sim \text{Ber}(p_n), \quad p_n = \frac{p \gamma^{N_{n-1}}}{p \gamma^{N_{n-1}} + (1-p)\gamma^{n-1-N_{n-1}}},
\end{align*}
where $N_i := \sum_{k=1}^i X_k$ is the number of balls in urn $1$ at time $i$ (and therefore $i - N_i$ is the number of balls in urn $0$). For convenience, define $S_0 := 0$ and $S_i := i - 2N_i$ for $i\in\N$. The conditional success probability in round $i \geq 1$ can be written as 
\begin{equation}\label{eq:cond_succ_prob}
  p_i(\gamma) := \frac{p}{p + (1-p)\gamma^{S_{i-1}}}.
\end{equation}
We also define the limiting cases $\gamma \in \{0, 1\}$. As $\gamma \to 1$, $p_i(\gamma) \to p$, so trials become independent, i.e.\ $p_i(1) := p$ for all $i\in\N$. As $\gamma \to 0$, $p_i(\gamma)$ tends to $1$ if $S_{i-1} > 0$ and to $0$ if $S_{i-1} < 0$, and equals $p$ if $S_{i-1} = 0$. Started at $S_0 = 0$, the limiting process therefore alternates, and
\begin{equation}\label{eq:p_limits}
p_i(0) :=
  \begin{cases}
    p & \text{when $i$ is odd,}\\
    1-X_{i-1} & \text{when $i$ is even.}
  \end{cases}
\end{equation}
The above description fully characterizes the data generating process, and we can now consider the problem of estimating $p$ from data $(X_1,\ldots,X_n)$.

\section{Maximum likelihood estimation for the initial probability of success}\label{sec:MLE}

In the rest of the presentation we concentrate on the case where $\gamma$ is known, and the primary quantity of interest for estimation is $p$. Although similar results can be provided for joint estimation of $\gamma$ and $p$, considering $\gamma$ to be known streamlines and clarifies the presentation.

A natural way to proceed is to write the likelihood of $p$ for observations $X_1, \dots, X_n$. As the likelihood is strictly positive, we can consider the log-likelihood. First, define 
\[ \ell(p, X, s) := X \log\left\{\frac{p}{p + (1-p)\gamma^{s}}\right\} + (1-X)\log\left\{ \frac{\gamma^{s}(1-p)}{p + (1-p)\gamma^{s}} \right\}. \]
As $\gamma$ is fixed we omit it from the notation. The (normalized) log-likelihood is
\begin{align*}
  \ell_n(p) &:= \ell(p \mid \gamma, X_1, \dots, X_n) = \frac{1}{n} \sum_{i=1}^n \ell(p, X_i, S_{i-1}).
\end{align*}
Now, we can define the maximum likelihood estimator (MLE) of $p$. To avoid the usual regularity issues at the boundary of the parameter space we assume $p \in [p_{\min}, p_{\max}]$, where $0<p_{\min}<p_{\max}<1$ are known, and define the MLE for $p$ as
\begin{equation}\label{eq:mle}
	\hat{p}_n := \argmax_{\tilde{p} \in [p_{\min}, p_{\max}]} \ell_n(\tilde{p}).
\end{equation}

\begin{figure}[t]
  \centering
  \begin{subfigure}[t]{0.49\textwidth}
    \centering
    \includegraphics[width=\textwidth]{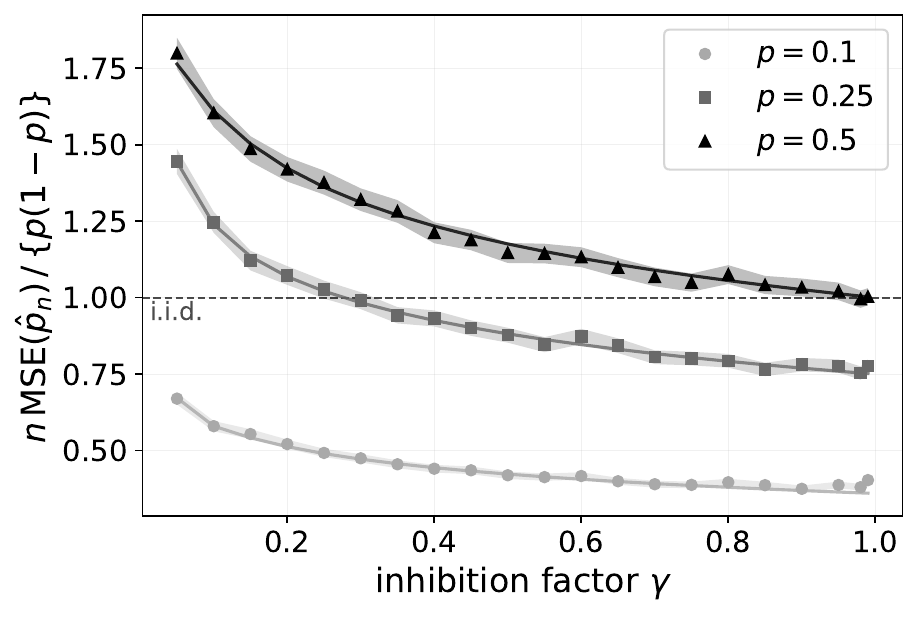}
    \caption{}
    \label{fig:mle_mse}
  \end{subfigure}
  \begin{subfigure}[t]{0.49\textwidth}
    \centering
    \includegraphics[width=\textwidth]{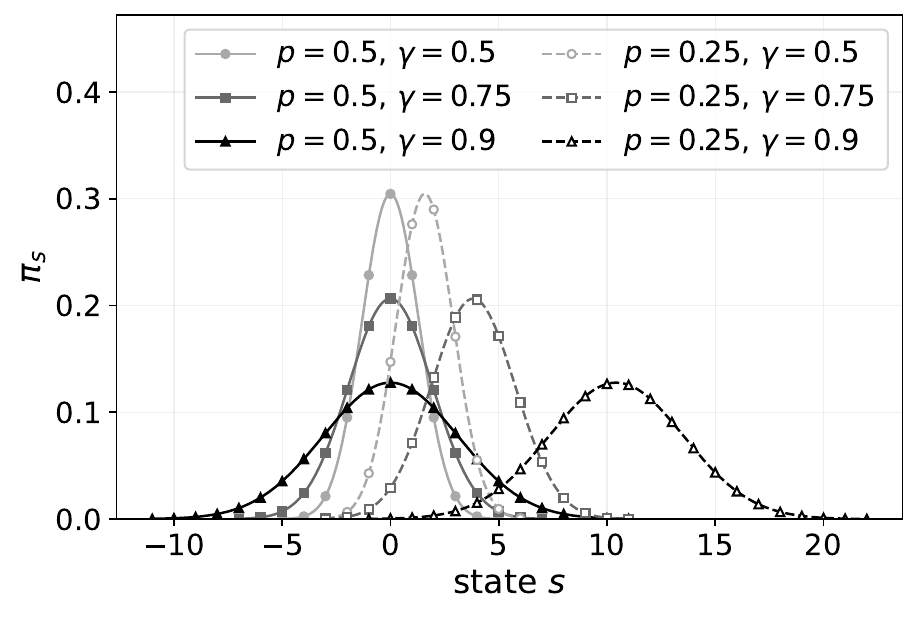}
    \caption{}
    \label{fig:stationary_distribution}
  \end{subfigure}
  \caption{(\subref{fig:mle_mse}) Empirical MSE ($n = 1000$, $10\,000$ repetitions) of the MLE relative to the i.i.d.\ case $p(1-p)/n$, as a function of $\gamma$. Bands depict $\pm 2$ standard errors. (\subref{fig:stationary_distribution}) Stationary distribution $\pi$ of the Markov chain $(S_i)_{i \in \N_0}$ for different combinations of $p, \gamma$ (see Prop.~\ref{prop:stationary_distribution}). Markers at integer values $s \in \Z$, with a continuous extension of $\pi$ interpolating curves in between.}
\end{figure}

The estimator is well defined, as asserted in Theorem~\ref{thm:asymptotic_normality}. The next natural question pertains to the performance of this estimator. An empirical analysis signals that, not unexpectedly, this estimator is consistent, and that the Mean Squared Error (MSE) converges to zero at rate $1/n$. Figure~\ref{fig:mle_mse} depicts empirical estimates of the rescaled MSE for various values of $p$ and $\gamma$, showcasing however an intriguing phenomenon. Specifically, depending on the value of $\gamma$, the MSE of the MLE can be higher or lower than that of the MLE estimator in the i.i.d.\ case. Perhaps even more surprisingly, the largest efficiency gains occur when $\gamma$ exceeds a certain value, and increase further as $\gamma$ approaches 1 (corresponding in the limit to the i.i.d.\ case). This empirical observation prompts the rigorous analysis that follows, aimed at shedding light upon this surprising phenomenon.

In a similar setting as ours, which can be framed as an up-and-down experiment design \citep{Dixon_1948}, \citet{Lord_1968} computed the finite-sample information of simple test scores for $n = 10$ and $n = 60$, and found the same pattern: the up-and-down design can be more informative than repeating every trial independently when $p \neq 1/2$ and is less informative when $p = 1/2$. We show this effect holds asymptotically, and investigate the nature of the transition. The approach of \citet{Christensen_2026} is used to verify consistency and asymptotic normality for the MLE, and we establish local asymptotic normality to show asymptotic efficiency. While we focus only on the initial success probability $p$ for clarity of presentation, it is worth noting that the joint estimator of $p$ and $\gamma$ is also consistent and asymptotically normal \citep{Christensen_2026}, and that the marginal properties of the corresponding estimator of $p$ remain exactly the same.

It is important to note that it is not necessarily surprising to attain better estimator performance by inducing biases in the sampling process, as is the case here. This idea is at the heart of \emph{active learning}, where the sampling process is sequentially shaped to maximize the information gain \citep[see][and references therein]{Hanneke_2014,Castro_2008}. In non-parametric settings this flexibility is even able to improve minimax convergence rates of estimation. That being said, the typical mechanisms leading to such improvement are somewhat elaborate even in relatively simple settings \citep[e.g.][]{Burnashev_1974} and must be carefully designed to achieve optimal (e.g., minimax) performance. Achieving such strong gains typically relies on constructions leading to extremely strong and long-range dependencies. However, in the present situation, the dependency mechanism is rather simple. Furthermore, the highest asymptotic efficiency gains are obtained when dependency is weak, adding to the surprise.

To proceed with the analysis of the MLE, recall that $N_i=\sum_{k=1}^i X_k$ and that $S_i = i - 2N_i$. The stochastic process $(S_i)_{i \in \N_0}$ takes values in $\Z$ with $\pm 1$ jumps, and its characterization plays a crucial role in the analysis and intuition behind the phenomena above. Clearly
\[ X_i | (X_1, \dots, X_{i-1}) \stackrel{d}{=} X_i | N_{i-1} \stackrel{d}{=} X_i | S_{i-1}, \]
where $ N_0:=0=S_0$. Formulated as a recursion, $ S_i = S_{i-1} + Q_i;\  Q_i := 1 - 2X_i \in \{-1, 1\},$ with transition probabilities corresponding to the conditional success probabilities above:
\begin{equation}
  \begin{aligned}
    \P(Q_i = -1 \vert S_{i-1} = s) &= \frac{p}{p + (1-p) \gamma^s} =: q_s(p), \\
    \P(Q_i = 1 \vert S_{i-1} = s) &= \frac{(1-p) \gamma^s}{p + (1-p) \gamma^s} = 1-q_s(p).
  \end{aligned}
  \label{eq:markov_transitions}
\end{equation}
The following result gives a sharp characterization of the stochastic process $(S_i)_{i \in \N_0}$:
\begin{proposition}\label{prop:stationary_distribution}
Let $p \in (0,1)$, $\gamma \in (0,1)$ and define
\begin{equation*}
\eta_s := \left(\frac{1-p}{p}\right)^s \gamma^{s(s-1)/2} \{p + (1-p)\gamma^s \};\quad (s \in \mathbb{Z}).
\end{equation*}
The time-homogeneous Markov chain $(S_i)_{i \in \N_0}$ has a unique stationary distribution $\pi:\mathbb{Z}\to\mathbb{R}_0^+$ given by $\pi_s := \frac{1}{Z} \eta_s$, where $Z:=\sum_{s\in\mathbb{Z}} \eta_s<\infty$.
\end{proposition}
Unfortunately, the normalizing constant $Z$ does not have an elementary closed form, although it can be approximated as accurately as needed via a truncation argument, as shown in Section~\ref{sec:truncation} of the appendix. The shape of the stationary distribution is, nevertheless, explicit. As can be seen in Fig.~\ref{fig:stationary_distribution}, the distribution has support concentrated around $s^* := \log_\gamma\{p/(1-p)\}$, with variance controlled by $\gamma$. Evaluating the formula for $q_s$ in \eqref{eq:markov_transitions} at real $s$, with fixed $p$, yields a continuous function that is strictly increasing in $s$ and equals $1/2$ exactly at $s = s^*$. Note that $s^*$ need not be an integer. Lemma~\ref{lem:shift} in the appendix makes the above statements concrete by showing $\pi$ is a mixture of two discretized Gaussians centered at $s^* \pm 1/2$, with variance $1/(-\log\gamma)$, and that therefore changing $p$ only shifts the stationary distribution. The properties of the MLE of $p$ hinge quite crucially on the \emph{centring} of this process around $s^*$, and the magnitude of the process fluctuations around that point, as we shall see.

The study of the MLE $\hat{p}_n$ requires a characterization of the normalized $n$-sample score for $p$, 
\begin{equation}\label{eq:score_n}
  \ell_n'(p) := \frac{1}{n} \sum_{i=1}^n \ell'(p, X_i, S_{i-1}) = \frac{1}{n} \sum_{i=1}^n \left\{ \frac{X_i}{p} - \frac{1-X_i}{1-p} - \frac{1 - \gamma^{S_{i-1}}}{p + (1-p)\gamma^{S_{i-1}}} \right\}.
\end{equation}
It is convenient to re-parameterize the score in terms of log-odds $\theta(p):=\theta = \log\{p/(1-p)\}$, leading to a simpler and insightful expression for the transition probabilities \eqref{eq:markov_transitions} given by
\begin{equation}\label{eq:logodds}
  q_s = q_s(p) = \operatorname{logistic}(\theta - s\log\gamma) \quad (s \in \Z).
\end{equation}
Since $q_s$ is a logistic function of $\theta$, and $\d \theta/\d p = 1/\{p(1-p)\}$, \eqref{eq:score_n} reduces to (see appendix),
\begin{equation}\label{eq:score}
  \ell'(p, X, s) = \frac{X - q_s(p)}{p(1-p)}, \qquad \ell_n'(p) = \frac{1}{n p(1-p)} \sum_{i=1}^n \left\{X_i - q_{S_{i-1}}(p)\right\}.
\end{equation}
Conditionally on $S_{i-1} = s$, each trial $X_i$ is thus an observation from a logistic regression with intercept $\theta$, known slope $-\log \gamma > 0$, and covariate $s$. Let $\F_i = \sigma(X_1, \dots, X_i)$ denote the natural filtration. The conditional Fisher information of the $i$th trial depends on the past only through the current state as $E\{-\ell''(p, X_i, S_{i-1}) \mid \F_{i-1}\} = I_{S_{i-1}}(p\mid\gamma),$ where for $s \in \Z$
\begin{equation}\label{eq:statewise_info}
  I_s(p\mid\gamma) := \frac{q_s(1-q_s)}{\{p(1-p)\}^2} = \frac{\gamma^s}{p(1-p)\{p + (1-p)\gamma^s\}^2}.
\end{equation}
We call $I_s(p \mid \gamma)$ the statewise Fisher information and denote its stationary average by 
\begin{equation}\label{eq:fisher_info}
    \mathcal{I}(p\mid\gamma) := \sum_{s\in\Z} \pi_s I_s(p\mid\gamma).
\end{equation}
For $\gamma = 1$, the statewise information is $I_s(p \mid 1) = 1/\{p(1-p)\}$ for every $s$, so $\mathcal{I}(p \mid 1) = 1/\{p(1-p)\}$, the information of a single Bernoulli trial. The following theorem fully characterizes the asymptotic properties of the MLE:
\begin{theorem}\label{thm:asymptotic_normality}
  Let $\gamma \in (0,1)$ and $p \in (p_{\min}, p_{\max})$. Then $0 < \mathcal{I}(p\mid\gamma) < \infty$, and
  \[ \frac{1}{n}\sum_{i=1}^n I_{S_{i-1}}(p\mid\gamma) \xrightarrow[n\to\infty]{\text{a.s.}} \mathcal{I}(p\mid\gamma). \]
  The maximum likelihood estimator \eqref{eq:mle} is well-defined, consistent and asymptotically normal:
  \[ \sqrt{n} (\hat{p}_n - p) \xrightarrow[n\to\infty]{\text{d}} \mathcal{N}\left(0, \mathcal{I}(p\mid\gamma)^{-1}\right). \]
  Moreover, $\hat{p}_n$ is regular and efficient in the sense that no other regular estimator of $p$ has asymptotic variance smaller than $\mathcal{I}(p\mid\gamma)^{-1}$.
\end{theorem}

The proof in the appendix verifies the conditions of Theorem~1 of \citet{Christensen_2026} for our model in log-odds, and transfers the result from $\theta$ to $p$ via the delta method. Essentially, the MLE is well-defined because the log-likelihood is strictly concave in $\theta$ and the parameter set is compact. Efficiency holds because the model is locally asymptotically normal, so that the convolution theorem \citep[Chapter~8]{Hajek_1970, vanderVaart_1998} applies.

Having established the above result, the key to understanding the intriguing phenomenon lies in the study of the Fisher information $\mathcal{I}(p\mid\gamma)$ and its comparison to $\mathcal{I}(p\mid 1)$, analytically replicating the observations in Fig.~\ref{fig:mle_mse} and providing intuition. In the appendix, we provide an approximation allowing accurate computation of $\mathcal{I}(p \mid \gamma)$.

\section{Superinformation: an efficiency gain through inhibition}\label{sec:superinformation}

\begin{figure}[t]
  \centering
  \begin{subfigure}[t]{0.49\textwidth}
    \centering
    \includegraphics[width=\textwidth]{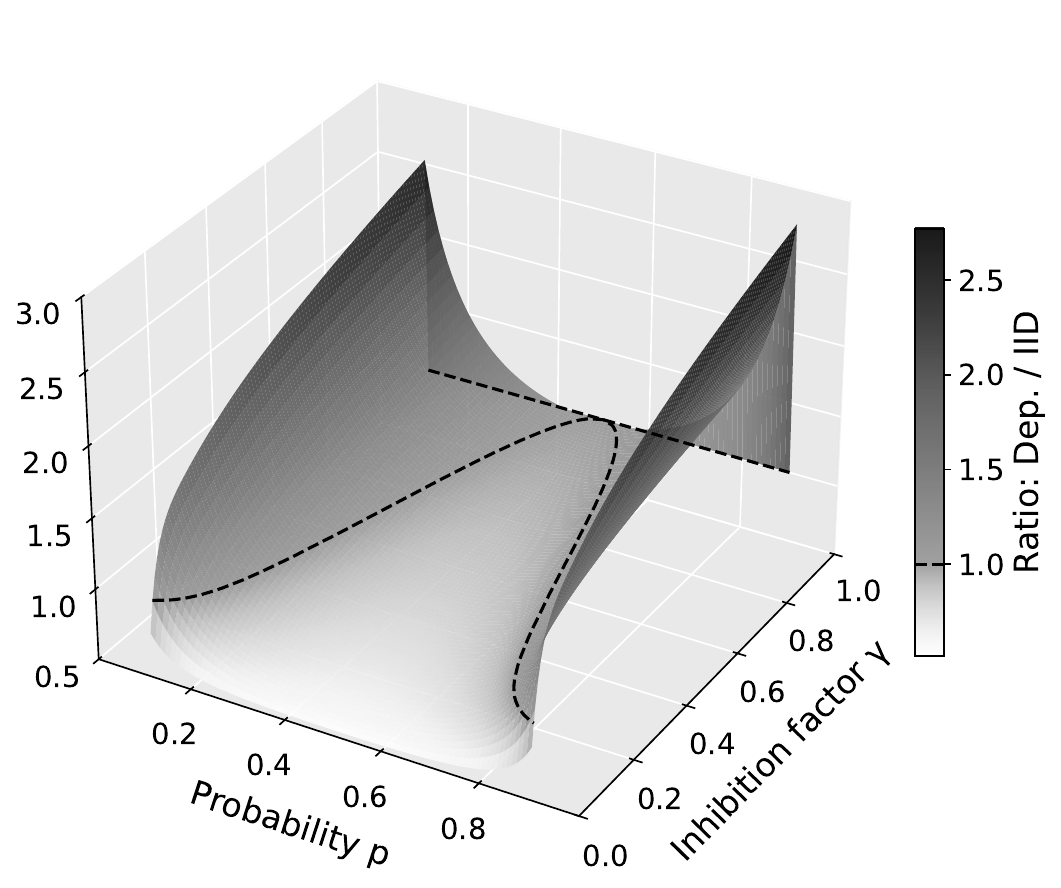}
    \caption{}
    \label{fig:p_and_gamma}
  \end{subfigure}
  \begin{subfigure}[t]{0.49\textwidth}
    \centering
    \includegraphics[width=\textwidth]{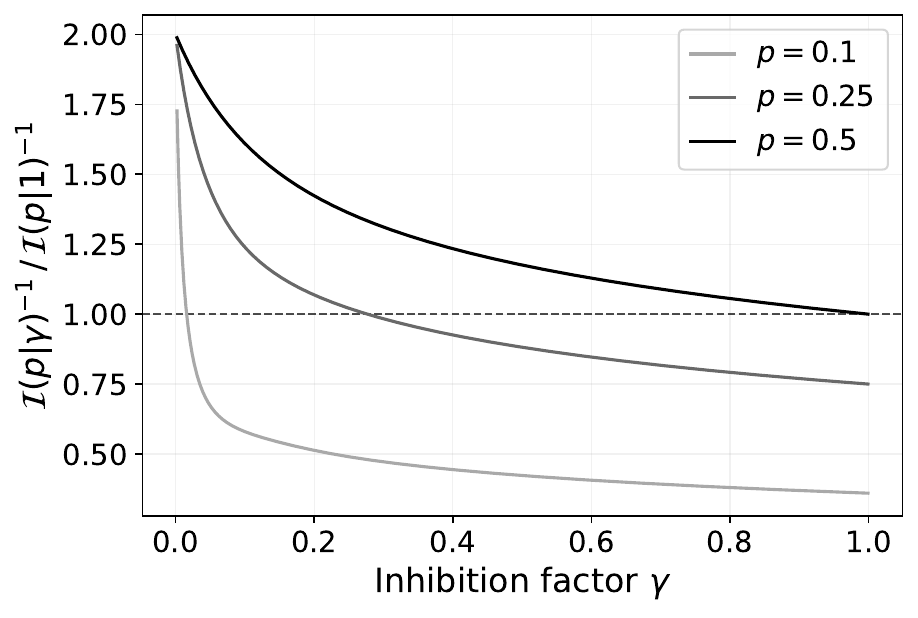}
    \caption{}
    \label{fig:superinformation}
  \end{subfigure}
  \caption{(\subref{fig:p_and_gamma}) Ratio between the Fisher information of the process with inhibition and the i.i.d.\ process at each combination of $\gamma$ and $p$; dashed line at coincidence. (\subref{fig:superinformation}) Ratios of asymptotic variances (i.e. inverse Fisher information) as a function of $\gamma$ for three values of $p$. At $\gamma \approx 0$ the variance is approximately twice the value $\{p(1-p)\}$ for the i.i.d.\ case at $\gamma = 1$. As $\gamma \uparrow 1$, it tends to $\{4p^2(1-p)^2\}$, below the i.i.d.\ value for $p \neq 1/2$.}
  \label{fig:information}
\end{figure}

For fixed $p$, we can study how the information about $p$ depends on the inhibition level $\gamma$; see Fig.~\ref{fig:information}. At $\gamma = 0$, only odd-numbered trials carry information about $p$ by \eqref{eq:p_limits}, so $\mathcal{I}(p\mid 0)$ is exactly half the information in the i.i.d.\ case. As $\gamma$ increases from $0$ to $1$, $\mathcal{I}(p\mid\gamma)$ varies continuously and generally increases. Since $\gamma = 1$ is the i.i.d.\ case, one may expect $\mathcal{I}(p\mid\gamma)$ to stay below the i.i.d.\ value $\mathcal{I}(p\mid 1)$. Surprisingly, for $p \neq 1/2$ it exceeds $\mathcal{I}(p\mid 1)$ when $\gamma$ is close to $1$, a phenomenon we term \emph{superinformation}. Since the asymptotic variance of the MLE is $\mathcal{I}(p\mid\gamma)^{-1}$ by Theorem~\ref{thm:asymptotic_normality}, superinformation means the MLE under inhibition is asymptotically more precise than the MLE for i.i.d.\ trials with the same $p$. This opposes the common statistical intuition that independent trials are most informative: here, making the trials dependent increases information about $p$. Fig.~\ref{fig:information} shows this for a few values of $p$; we prove it holds for every $p \neq 1/2$, and derive an exact criterion for superinformation and an explicit threshold on $\gamma$ above which it occurs.

For this purpose, consider the more revealing reparametrization in terms of log-odds $\theta=\log\frac{p}{1-p}$.  The Fisher information of $X_i$ with respect to $\theta$ is, conditionally on $S_{i-1} = s$, given by $q_s(1-q_s) \leq 1/4$ by \eqref{eq:statewise_info}, with equality if and only if $q_s = 1/2$, which for a state $s \in \Z$ requires $s = s^*$. That is, a Bernoulli trial is most informative about its log-odds when it is a fair coin toss. Averaging \eqref{eq:statewise_info} over $\pi$ in \eqref{eq:fisher_info} gives, for $S \sim \pi$,
\begin{equation}\label{eq:chain_rule}
  \mathcal{I}(p\mid\gamma) = \frac{\mathcal{J}(\theta\mid\gamma)}{\{p(1-p)\}^2}; \quad \mathcal{J}(\theta\mid\gamma) := E\bigl[q_S(1-q_S)\bigr],
\end{equation}
where $\mathcal{J}$ denotes the Fisher information with respect to $\theta$. The factor $\{p(1-p)\}^{-2}$ in \eqref{eq:chain_rule} does not depend on $\gamma$, so the ratio in Fig.~\ref{fig:p_and_gamma} coincides for both parametrizations, and we may work with $\theta$ instead of $p$. The following theorem provides a sharp characterization of the Fisher information
\begin{theorem}\label{thm:variance_decomposition}
  Let $p, \gamma \in (0,1)$. Then
  \begin{enumerate}[(i)]
  \item \label{item:zero_drift} For $S \sim \pi$ we have $E[q_S] = 1/2$ and $\mathcal{J}(\theta\mid\gamma) = 1/4 - \operatorname{var}(q_S)$.
  \item \label{item:loss_condition} At independence $\mathcal{J}(\theta\mid 1) = p(1-p) = 1/4 - (p-1/2)^2$, and thus superinformation, i.e. $\mathcal{I}(p \mid \gamma) > \mathcal{I}(p \mid 1)$, occurs if and only if $\operatorname{var}(q_S) < (p-1/2)^2$.
  \end{enumerate}
\end{theorem}

This theorem, proved in the appendix, provides the necessary intuition. Part~\ref{item:zero_drift} is a zero-drift condition $0 = E[S_i - S_{i-1}] = 1 - 2E[q_S]$, meaning that in the long run both urns fill at the same rate. Part~\ref{item:loss_condition} relies on the identity $p(1-p) = 1/4 - (p - 1/2)^2$: a trial with success probability $p$ carries information $1/4$ about its log-odds, minus the squared distance of $p$ from $1/2$ that can be understood as the penalty for being away from $1/2$. Averaging over trials in our setting, the loss relative to $1/4$ decomposes as
\[ \tfrac14 - \mathcal{J}(\theta\mid\gamma) = E\bigl[(q_S - \tfrac12)^2\bigr] = \bigl(E[q_S] - \tfrac12\bigr)^2 + \operatorname{var}(q_S). \]
In the i.i.d.\ case every trial has $q_S = p$, so the loss is the squared penalty $(p - 1/2)^2$ alone. By having $E[q_S] = 1/2$ from \ref{item:zero_drift}, the inhibition steers the (expected) probability towards $1/2$, and thus removes the penalty incurred by the difference $p - 1/2$. Yet the price to pay is the variance $\operatorname{var}(q_S)$, that will no longer be zero. Superinformation occurs precisely when the fluctuations of $q_S$ around $1/2$ cost less than the penalty they remove. At $p = 1/2$ there is no penalty, and since $\operatorname{var}(q_S) > 0$, we obtain the following corollary to Theorem~\ref{thm:variance_decomposition}.

\begin{corollary}\label{cor:half_information}
  For all $\gamma \in (0, 1)$: $\mathcal{I}(1/2 |\gamma) < \mathcal{I}(1/2 |1) = 4$.
\end{corollary}

The effect at $p=1/2$ in Corollary~\ref{cor:half_information} was noticed by \citet{Wetherill_1963}, where it is stated that no design yields information greater than $1/4$ per trial for the log-odds. In addition, \citet[Table~12]{Wetherill_1963} lists the asymptotic variance of the up-and-down maximum likelihood estimator for several fixed step sizes. When $s^*$ is an integer, this variance equals $1/\mathcal{J}(\theta\mid\gamma)$ with step size $-\log\gamma$. However, the up-and-down design is not compared to the independent case, and we are not aware of a general condition for superinformation in the literature.

For $p \neq 1/2$, more care is required. The next theorem, proven in the appendix, shows that the Fisher information for $p$ is higher under weak inhibition, that is, for $\gamma$ close to $1$, than in the i.i.d.\ case $\gamma = 1$. Weak inhibition therefore facilitates the estimation of $p$.

\begin{theorem}\label{thm:superinformation}
  Let $p \in (0, 1) \backslash \{1/2\}$ and define $\overline{\gamma} := \{(1-p)/p\}^{2(2p-1)}$. For all $\gamma \in [\overline{\gamma}, 1)$
  \[ \mathcal{I}(p \mid \gamma) > \mathcal{I}(p|1) = \frac{1}{p(1-p)}, \]
  and $\mathcal{I}(p\mid\gamma) \to 1/\{4p^2(1-p)^2\}$ as $\gamma \uparrow 1$.
\end{theorem}

\begin{remark}
The bound $\overline{\gamma}$ in Theorem~\ref{thm:superinformation} is sufficient but conservative, since the minimal threshold $\gamma^*$, defined in the appendix, satisfies $\gamma^* \leq \overline{\gamma}$. The two are close when $p$ is near $1/2$, as well as near the boundaries $p \in \{0,1\}$. While $\gamma^*$ has no closed form, numerically one can verify that superinformation fails for every $\gamma < \gamma^*$.
\end{remark}

Theorems~\ref{thm:variance_decomposition} and \ref{thm:superinformation} provide the explanation and insight on the phenomena in Fig.~\ref{fig:superinformation}. By Theorem~\ref{thm:variance_decomposition}(i) and \eqref{eq:chain_rule}, $\mathcal{I}(p\mid\gamma) = \{1/4 - \operatorname{var}(q_S)\}/\{p(1-p)\}^2$, so the curves are determined by how $\operatorname{var}(q_S)$ depends on $\gamma$ and $p$. By \eqref{eq:logodds}, the log-odds of $q_s$ is linear in $s$ with slope $-\log\gamma$, so adjacent states differ in log-odds by $-\log\gamma$. Under weak inhibition ($\log \gamma \approx 0$), adjacent states therefore have nearly the same success probability, so although $S$ spreads over many states, $\theta - S \log \gamma$ stays near $0$ and $q_S \approx 1/2$. Under strong inhibition, it varies more, and $q_S$ alternates between values far from $1/2$. Moreover, as shown in Lemma~\ref{lem:shift} in the appendix, $\pi_s$ and $q_s$ depend on $p$ only through $s - s^*$, so changing $p$ shifts the stationary profile relative to the lattice $\Z$ (see Fig.~\ref{fig:stationary_distribution}), having a limited impact in the variation of $q_S$. Consequently, unless $\gamma$ is small, $\mathcal{J}(\theta\mid\gamma)$ is nearly independent of $p$. Unlike the inhibited one, the i.i.d.\ experiment loses more information the further $p$ is from $1/2$, yielding the shape in Fig.~\ref{fig:p_and_gamma}. 
Finally, the limit as $\gamma \uparrow 1$ in Theorem~\ref{thm:superinformation} differs from $\mathcal{I}(p\mid 1)$ because $|s^*| \to \infty$ as $\gamma \uparrow 1$ for $p \neq 1/2$. So, the chain started at $S_0 = 0$ takes increasingly long to reach stationarity. For fixed $n$, $\mathcal{I}_n(p\mid\gamma)$ is continuous at $\gamma = 1$, so the limits $n \to \infty$ and $\gamma \uparrow 1$ do not commute. This explains the ``gap'' between the curves and the values at $\gamma = 1$ in Fig.~\ref{fig:superinformation}.

\section{Discussion}\label{sec:discussion}

Introducing dependence to improve estimation is not new in itself. This principle drives active learning and adaptive sensing, where data collection depends on previous outcomes \citep{Castro_2008,Hanneke_2014,Castro_2014}. These gains, however, rely on mechanisms that create strong, long-range dependence between observations and that are typically handcrafted for the specific problem at hand. In contrast, the model in this article is striking for its simplicity. Trial $i$ depends on the entire past, but only through the current imbalance $S_{i-1}$ between failures and successes. The mechanism is fixed in advance and governed by a single parameter. Even so, whenever $p \neq 1/2$, it increases the information about $p$ for all $\gamma$ above an explicit threshold. 
More surprisingly, the gain is largest when the dependence is weakest, that is, for $\gamma$ close to $1$, the regime seemingly closest to the i.i.d.\ setting. 
This is not a paradox: as Theorems~\ref{thm:variance_decomposition} and \ref{thm:superinformation} show, even (very) weak inhibition asymptotically removes the penalty for $p \neq 1/2$ while costing almost nothing in fluctuations.

\section*{Declaration of the use of generative AI and AI-assisted technologies}

During the preparation of this work the authors used Anthropic's Claude Opus 5.5 for code generation, grammar checks, and ideation. After using this tool/service the authors reviewed and edited the content as necessary and take full responsibility for the content of the publication.

\section*{Acknowledgement}
Research funded by the Eindhoven Artificial Intelligence Systems Institute (EAISI) Exploratory Multidisciplinary Artificial Intelligence Research Program (EMDAIR) project \emph{AICrowd}.

\newpage
\appendix

\section*{Appendix}

In this appendix, we begin by presenting detailed proofs of the results discussed in the main article. Additionally, some technical lemmas are introduced that are necessary for proving the main results, or give some further technical support to the insights of the main article. In Section~\ref{sec:theorem_discussion}, we provide some additional discussion of Theorem~\ref{thm:superinformation}. Finally, the appendix ends with a section deriving an accurate truncation-based approximation of the Fisher information $\mathcal{I}(p \mid \gamma)$, as well as a bound on its error.

\begin{figure}[ht]
  \centering
  \begin{subfigure}[ht]{0.49\textwidth}
    \centering
    \includegraphics[width=\textwidth]{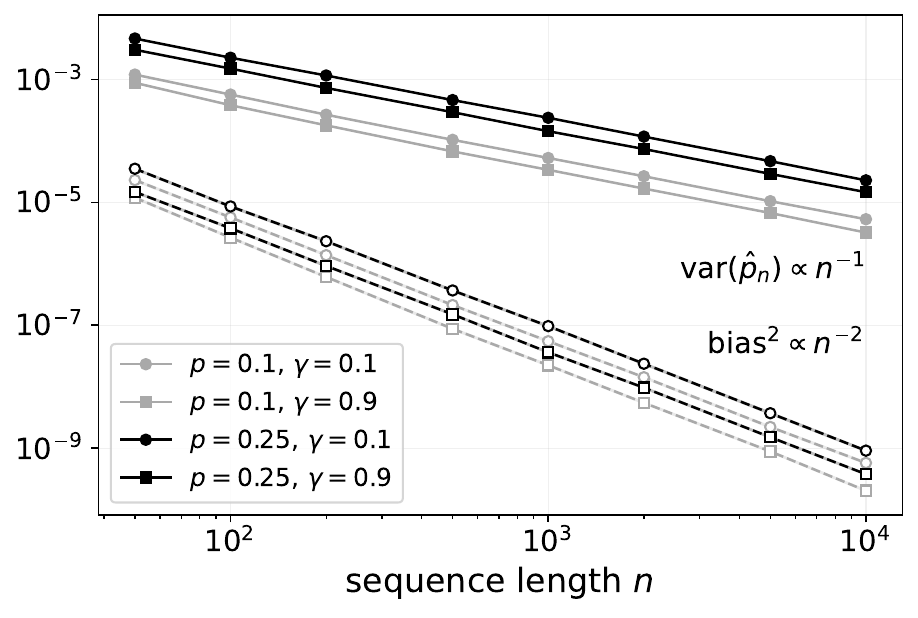}
    \caption{}
    \label{fig:mle_bias_vs_variance}
  \end{subfigure}
  \begin{subfigure}[ht]{0.49\textwidth}
    \centering
    \includegraphics[width=\textwidth]{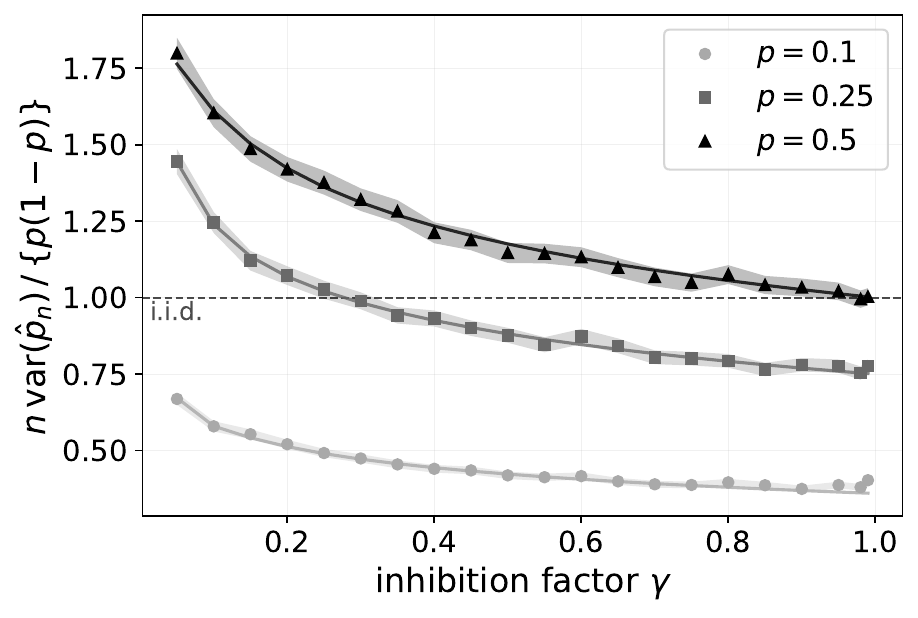}
    \caption{}
    \label{fig:mle_variance}
  \end{subfigure}
  \caption{(\subref{fig:mle_bias_vs_variance}) Empirical performance of the MLE for $p$ as a function of $n$ (log-log scale), showing squared bias (dashed) and variance (solid) for different parameter choices. (\subref{fig:mle_variance}) Empirical variance of the MLE ($n = 1000$, $10\,000$ repetitions) relative to the i.i.d.\ case for several values of $p$ as a function of $\gamma$. Bands depict $\pm2$ standard errors.}
\end{figure}

Figure~\ref{fig:mle_bias_vs_variance} shows the squared bias and variance of the MLE discussed in Section~\ref{sec:MLE} as a function of $n$, illustrating the behaviour of the individual components of the MSE (see Fig.~\ref{fig:mle_mse}). In particular, the squared bias decays at a faster rate than the variance. As a result, the MSE's behaviour for large $n$ is dominated by the variance of the MLE, which thus has a similar shape when considered as a function of $\gamma$ as the MSE itself, see Fig.~\ref{fig:mle_variance}.

\section{Proofs and technical results for Section~\ref{sec:MLE}}

The following proof shows that the Markov chain $(S_i)_{i \in \N_0}$ has a unique stationary distribution $\pi$.

\begin{proof}[Proof of Proposition \ref{prop:stationary_distribution}]
  Recall that $(S_i)_{i\in\N_0}$ is a Markov chain with state space $\mathbb{Z}$. A stationary distribution $\pi$, if it exists, must satisfy a global balance equation, i.e. $\pi = \pi P$, where $P$ is the transition kernel. In our case, this condition is implied by the stronger condition of detailed balance, i.e. the local condition that the flow from state $s$ to $s+1$ must equal the flow from $s+1$ to $s$. To see this, rewrite global balance for any state $s \in \Z$ as $\pi_s = \pi_{s-1} (1-q_{s-1}) + \pi_{s+1} q_{s+1}$. Assuming detailed balance holds, we have $\pi_s (1-q_s) = \pi_{s+1} q_{s+1}$. So, $\pi_{s-1} (1-q_{s-1}) = \pi_s q_s$ and $\pi_{s+1} q_{s+1} = \pi_s (1-q_s)$. Plugging this in immediately yields global balance.

  To prove existence of a stationary distribution we can now construct it from detailed balance. Start with
  \[ \pi_{s+1} = \pi_s \frac{1-q_s}{q_{s+1}}. \]
  Plugging in the formulas for the transitions and expanding the product yields
  \begin{align*}
    \pi_s  = \pi_0 \prod_{i=0}^{s-1} \frac{1-q_i}{q_{i+1}} = \pi_0 \left(\frac{1-p}{p}\right)^s \gamma^{s (s-1) / 2} \frac{p + (1-p) \gamma^s }{p + (1-p) \gamma^0} = \pi_0 \left(\frac{1-p}{p}\right)^s \gamma^{s (s-1) / 2}  ( p + (1-p) \gamma^s )
  \end{align*}
  for $s \geq 0$. In an analogous fashion, for $s < 0$, the product telescopes backward the same way, and we get exactly the same expression. To obtain $\pi_0$, use the fact that $\sum_{s \in \Z} \pi_s = 1$ by definition to get 
  \[ \pi_0^{-1} = \sum_{s \in \Z} \left(\frac{1-p}{p}\right)^s \gamma^{s (s-1) / 2}  ( p + (1-p) \gamma^s ) =\sum_{s\in\Z} \eta_s = Z. \]

  It remains to show $Z < \infty$. Since $p + (1-p)\gamma^s \leq \max(1, \gamma^s) \leq \gamma^{-|s|}$,
  \[ \eta_s \leq \exp\left\{ s \log\left(\frac{1-p}{p}\right) + \frac{s(s-1)}{2}\log\gamma - |s|\log\gamma \right\} = \exp\left\{ \frac{\log\gamma}{2}\, s^2 + \mathcal{O}(|s|) \right\} \]
  as $|s| \to \infty$. As $\log\gamma < 0$, the quadratic term dominates, so $\eta_s \leq \exp\{(s^2/4)\log\gamma\}$ for all sufficiently large $|s|$, and hence $Z < \infty$. Therefore, a stationary distribution $\pi$ exists.

  For uniqueness, we note that the chain is irreducible, which is clear from the definition, and it is positive recurrent as a stationary distribution exists. Then, it must also be unique \citep[Theorem 1.7.7]{Norris_1997}.
\end{proof}

The following lemma sheds light on the specific shape of the stationary distribution, and that, in particular, $p$ only shifts the profile of $\pi$ relative to $\Z$, as is visible in Fig.~\ref{fig:stationary_distribution}.

\begin{lemma}\label{lem:shift}
  Let $p, \gamma \in (0,1)$ and $s^* = \log_\gamma\{p/(1-p)\} = \theta/\log\gamma$. Then, for all $s \in \Z$,
  \[ q_s(p) = \frac{1}{1+\gamma^{\,s-s^*}} \qquad\text{and}\qquad \eta_s = C_{p, \gamma} \left\{\gamma^{(1/2)(s - s^* - 1/2)^2} + \gamma^{(1/2)(s - s^* + 1/2)^2} \right\}, \]
  where $C_{p, \gamma} > 0$ does not depend on $s$. In particular, for fixed $\gamma$, $q_s(p)$ and $\pi_s$ depend on $p$ only through $s - s^*$.
\end{lemma}

\begin{proof}[Proof of Lemma~\ref{lem:shift}]
  For the first statement, since $\gamma^{s^*}=p/(1-p)$, we have $\gamma^s = \gamma^{s^*}\gamma^{\,s-s^*} = \{p/(1-p)\}\gamma^{\,s-s^*}$, and therefore
  \[ q_s(p) = \frac{p}{p+(1-p)\gamma^s} = \frac{p}{p+p\gamma^{\,s-s^*}} = \frac{1}{1+\gamma^{\,s-s^*}}. \]
  For the second statement, expanding the term in braces and using $\{(1-p)/p\}^s = \gamma^{-s^* s}$ we get
  \begin{align*}
    \eta_s &= \left(\frac{1-p}{p}\right)^s \gamma^{s(s-1)/2}\{p + (1-p)\gamma^s\} = p \gamma^{(1/2) (s^2 - s - 2s^* s)} + (1-p)\gamma^{(1/2) (s^2 + s - 2s^* s)}.
  \end{align*}
  The exponents can be rewritten as
  \begin{align*}
    s^2 - s - 2s^* s &= (s - s^* - 1/2)^2 - (s^* + 1/2)^2, \text{ and}\\
    s^2 + s - 2s^* s &= (s - s^* + 1/2)^2 - (s^* - 1/2)^2.
  \end{align*}
  Plugging this in we obtain
  \begin{align}\label{eq:eta_rewrite}
    \eta_s &= p \gamma^{-(1/2) (s^* + 1/2)^2} \gamma^{(1/2) (s - s^* - 1/2)^2} + (1-p) \gamma^{-(1/2) (s^* - 1/2)^2} \gamma^{(1/2) (s - s^* + 1/2)^2} \notag \\
    &= C_{p, \gamma} \left\{\gamma^{(1/2)(s - s^* - 1/2)^2} + \gamma^{(1/2)(s - s^* + 1/2)^2} \right\},
  \end{align}
  where, again using $\gamma^{s^*} = p/(1-p)$,
  \[ C_{p, \gamma} = p \gamma^{-(1/2)(s^* + 1/2)^2} = (1-p)\gamma^{-(1/2)(s^* - 1/2)^2} > 0. \]
  Finally, since $\pi_s = \eta_s / \sum_{t\in\Z}\eta_t$, the constant $C_{p,\gamma}$ cancels, and $\pi_s$ depends on $p$ only through $s - s^*$.
\end{proof}

Several proofs in this appendix use the reparameterization $\theta = \log\{p/(1-p)\}$ in terms of log-odds, as explained in the main document. Under this parameterization $p = e^\theta/(1+e^\theta)$ and $q_s(\theta) = \operatorname{logistic}(\theta - s\log\gamma)$ by \eqref{eq:logodds}. In a slight abuse of notation, we re-use the notation for log-likelihood $\ell$ in this parameterization (the arguments of $\ell$ indicate which version is being used). Namely, $\ell(\theta, X, s) := X\log q_s(\theta) + (1-X)\log\{1-q_s(\theta)\}$ for the one-step contribution to the log-likelihood in this parametrization, which naturally coincides with $\ell(p, X, s)$ from Section~\ref{sec:MLE}. We define the derivatives of this log-likelihood with respect to $\theta$ in an analogous fashion. Since $q_s$ is a logistic function, $q_s'(\theta) = q_s(\theta)\{1-q_s(\theta)\}$, and therefore
\begin{equation}\label{eq:score_theta}
  \ell'(\theta, X, s) = q_{s}'(\theta) \left\{ \frac{X}{q_{s}(\theta)} - \frac{1-X}{1-q_{s}(\theta)} \right\} = X - q_{s}(\theta), \qquad \ell''(\theta, X, s) = -q_s(\theta)\{1-q_s(\theta)\}.
\end{equation}
This identity can be used as follows to derive the simplified expressions for the score of $p$ and the statewise Fisher information that are used in the main text.

\begin{proof}[Derivation of expressions \eqref{eq:score} and \eqref{eq:statewise_info}]
  Since $\d \theta/\d p = 1/\{p(1-p)\}$ expression \eqref{eq:score_theta} gives $\ell'(p, X, s) = \ell'(\theta, X, s)/\{p(1-p)\}$, which is the first identity in \eqref{eq:score}.  Summing over $i$ gives the second identity. Differentiating once more we get
  \begin{align*}
    \ell''(p, X, s) &= \frac{1}{p(1-p)} \frac{\d}{\d\theta} \ell'(\theta, X, s) \frac{\d\theta}{\d p} + \ell'(\theta, X, s) \frac{\d}{\d p} \left\{\frac{1}{p(1-p)}\right\} \\
    &= \frac{(2p - 1)\{X - q_{s}(p)\} - q_{s}(p)\{1 - q_{s}(p)\}}{p^2(1-p)^2}.
  \end{align*}
  Conditionally on $\F_{i-1}$, $X_i$ is Bernoulli with success probability $q_{S_{i-1}}(p)$, so the first term has conditional mean zero, and $E\{-\ell''(p, X_i, S_{i-1}) \mid \F_{i-1}\} = I_{S_{i-1}}(p\mid\gamma)$ with $I_s(p\mid\gamma) = q_s(1-q_s)/\{p(1-p)\}^2$. The second expression in \eqref{eq:statewise_info} follows from $q_s(1-q_s) = p(1-p)\gamma^s/\{p + (1-p)\gamma^s\}^2$.
\end{proof}

Several steps in the proofs below require the use of an ergodicity argument. Owing to the specific nature of the stochastic process $(S_i)_{i \in \N_0}$ the following holds:
\begin{lemma}\label{lem:ergodic}
Let $f \colon \Z \to \R$ be a bounded function. Then
\begin{equation}\label{eq:ergodic}
  \frac{1}{n} \sum_{i=1}^n f(S_{i-1}) \xrightarrow[n \to \infty]{\text{a.s.}} E[ f(S) ] = \sum_{s \in \Z} \pi_s f(s),
\end{equation}
where $S\sim\pi$.
\end{lemma}
\begin{proof}
Since $(S_i)_{i \in \N_0}$ is irreducible and positive recurrent, the ergodic theorem \citep[Theorem 1.10.2]{Norris_1997} immediately yields the result. While the chain has period $2$, since it moves by $\pm 1$ at each step, that version of the ergodic theorem does not require aperiodicity, concluding the proof.
\end{proof}

\begin{proof}[Proof of Theorem~\ref{thm:asymptotic_normality}]

This theorem establishes the MLE is consistent, asymptotically normal, and efficient, in the sense that it is the estimator with the smallest asymptotic variance among regular estimators. Regularity is defined in the sense of \citet[Section~8.5]{vanderVaart_1998}, which in turn draws on \citet{Hajek_1970}. Proving consistency and asymptotic normality is an application of Theorem~1 of \citet{Christensen_2026} to our setting, while proving efficiency requires some additional work.

  We begin by showing the convergence of the Fisher information. By \eqref{eq:statewise_info}, the statewise Fisher information satisfies 
  \[ 0 < I_s(p \mid \gamma) \leq \frac{1}{4 p^2 (1-p)^2} \]
  for all $s \in \Z$. Using Lemma~\ref{lem:ergodic} we immediately conclude that 
  \[ \frac{1}{n} \sum_{i=1}^n I_{S_{i-1}}(p \mid \gamma) \xrightarrow[n \to \infty]{\text{a.s.}} E \left[ I_S(p \mid \gamma) \right] = \mathcal{I}(p \mid \gamma). \]
  Furthermore, $0<\mathcal{I}(p \mid \gamma)<\infty$ since $I_s(p \mid \gamma)$ is positive and bounded, and $\pi_s > 0$ for all $s \in \Z$.

  Next, we prove well-definedness of the MLE. Writing $\ell_n(\theta)$ for the normalized log-likelihood in log-odds, via \eqref{eq:score_theta}, we get
  \[ \ell_n'(\theta) = \frac{1}{n} \sum_{i=1}^{n} \ell'(\theta, X_i, S_{i-1}) = \frac{1}{n} \sum_{i=1}^n \{X_i - q_{S_{i-1}}(\theta) \}, \quad \ell_n''(\theta) = -\frac{1}{n}\sum_{i=1}^n q_{S_{i-1}}(\theta)\{1 - q_{S_{i-1}}(\theta)\} < 0 \]
  for every $\theta \in \R$ and every outcome of $X_1, \dots, X_n$. So, $\ell_n$ is strictly concave in $\theta$. Define $\theta_{\min}$ and $\theta_{\max}$ as the log-odds of $p_{\min}$ and $p_{\max}$, respectively. Define
  \[ \hat\theta=\argmax_{\tilde\theta\in[\theta_{\min},\theta_{\max}]} \ell_n(\tilde\theta). \]
  Based on the above argument this is always well defined. Since $p \mapsto \theta$ is an increasing bijection from $[p_{\min}, p_{\max}]$ to $[\theta_{\min}, \theta_{\max}]$, the MLE maximizes the continuous, strictly concave function $\ell_n$ over a compact interval, so $\hat{p}_n$ exists and is unique for every $n \geq 1$.

  The argument also uses the unconstrained maximizer of $\ell_n$ over $\R$. The function $\ell_n'$ is continuous and strictly decreasing, with limit $N_n/n$ as $\theta\to-\infty$ and $N_n/n - 1$ as $\theta\to\infty$, which follows directly from \eqref{eq:logodds}. So, $\ell_n$ has a unique maximizer $\hat\theta_n$ over $\R$ if and only if $0 < N_n < n$. Note that $\P(0 < N_n < n)\to 1$ as $n\to\infty$ provided $p\in(0,1)$. To see this note that if $N_n = n$, then $S_{i-1} = -(i-1)$ for all $i$, and since $q_s$ is increasing in $s$, $\P(N_n = n) = \prod_{i=1}^n q_{-(i-1)} \leq q_{-1}^{\,n-1} \to 0$. Similarly, $\P(N_n = 0) = \prod_{i=1}^n (1-q_{i-1}) \leq (1-q_1)^{n-1} \to 0$. On the event $\{N_n = 0\} \cup \{N_n = n\}$ set $\hat{\theta}_n = 0$. Since this event has probability tending to $0$, the limits below are unaffected.

  To prove asymptotic normality, first recall that, in the log-odds parametrization, the model is a logistic regression with intercept $\theta$ and slope $-\log \gamma$, observed along the up-and-down design $S_i = S_{i-1} + 1 - 2X_i$. By Theorem~1 of \citet{Christensen_2026}, under the following four conditions, which we verify, $\sqrt{n}(\hat{\theta}_n - \theta)$ is asymptotically normal.
  \begin{enumerate}[(i)]
    \item \label{proof:i} \emph{Summable differentiability in quadratic mean (S-DQM) at $\theta$.} This holds for the up-and-down design with logistic link for any intercept and slope by Lemma~4 of \citet{Christensen_2026}. So, it holds for $\theta$ and the fixed slope $-\log \gamma$.
    \item \label{proof:ii} \emph{Convergence of the predictable quadratic variation.} By \eqref{eq:score_theta} and \eqref{eq:statewise_info},
    \begin{align*}
      \frac{1}{n}\sum_{i=1}^n E \left[ \ell'(\theta, X_i, S_{i-1})^2 \mid \mathcal{F}_{i-1}\right] &= \frac{1}{n} \sum_{i=1}^n q_{S_{i-1}}(1-q_{S_{i-1}}) \\
      &= \{p (1-p)\}^2 \frac{1}{n} \sum_{i=1}^{n}I_{S_{i-1}}(p \mid \gamma) \leq \frac14.
    \end{align*} 
    Therefore, as already shown using Lemma~\ref{lem:ergodic} this converges a.s. to $\mathcal{J}(\theta \mid \gamma) = p^2 (1-p)^2 \mathcal{I}(p \mid \gamma) > 0$.
    \item \label{proof:iii} \emph{Lindeberg condition.} For all $\varepsilon > 0$,
    \[ \frac{1}{n} \sum_{i=1}^{n} E \left[ \ell'(\theta, X_i, S_{i-1})^2 \1 \left\{ \lvert \ell'(\theta, X_i, S_{i-1}) \rvert \geq \sqrt{n} \varepsilon \right\} \mid \mathcal{F}_{i-1} \right] \xrightarrow[n \to \infty]{\text{prob.}} 0, \]
    where $\1$ denotes the indicator function. Indeed, $\lvert \ell'(\theta, X_i, S_{i-1}) \rvert \leq 1$ by \eqref{eq:score_theta}, so the sum vanishes for $n > \varepsilon^{-2}$. 
    \item \label{proof:iv} \emph{Concavity.} As shown above, $\ell_n(\theta)$ is strictly concave in $\theta$. 
  \end{enumerate}
  Therefore, a direct application of Theorem~1 of \citet{Christensen_2026} yields
  \[ \sqrt{n} (\hat{\theta}_n - \theta) \xrightarrow[n\to\infty]{\text{d}} \mathcal{N}\left(0, \mathcal{J}(\theta \mid \gamma)^{-1}\right). \]
  To translate this into a statement about $p$, first note that consistency of $\hat{\theta}_n$ is implied by asymptotic normality: $\hat{\theta}_n \to \theta$ in probability. Also, $\theta \in (\theta_{\min}, \theta_{\max})$, so the event
  \[ \mathcal{E}_n := \left\{0 < N_n < n, \; \hat{\theta}_n \in (\theta_{\min}, \theta_{\max}) \right\} \]
  has probability tending to $1$. On $\mathcal{E}_n$, $\operatorname{logistic}(\hat{\theta}_n)$ is the unique maximizer of $\ell_n(p)$ over $(0, 1)$ and it lies in $[p_{\min}, p_{\max}]$, so it is also the unique maximizer in \eqref{eq:mle}, that is $\hat{p}_n = \operatorname{logistic}(\hat{\theta}_n)$. Since $\P(\mathcal{E}_n) \to 1$, the term $\sqrt{n}(\hat{p}_n - p)$ has the same limit distribution as $\sqrt{n}(\operatorname{logistic}(\hat{\theta}_n) - p)$. The map $\theta \mapsto \operatorname{logistic}(\theta)$ is differentiable, and its derivative at $\theta$ is $p(1-p)$, so the delta method yields
  \[ \sqrt{n}(\hat{p}_n - p) \xrightarrow[n \to \infty]{d} \mathcal{N}\left(0, \frac{p^2 (1-p)^2}{\mathcal{J}(\theta \mid \gamma)}\right) = \mathcal{N}\bigl\{0, \mathcal{I}^{-1}(p \mid \gamma)\bigr\}. \]
  In particular, $\hat{p}_n - p = O_P(n^{-1/2})$, so $\hat{p}_n \to p$ in probability.

  It remains to prove that $\hat{p}_n$ is regular and efficient. For $h \in \R$, let $\Lambda_n(h) = n\{\ell_n(\theta + h/\sqrt{n}) - \ell_n(\theta)\}$ be the log-likelihood ratio of $\theta + h/\sqrt{n}$ against $\theta$, and let $\Delta_n = \sqrt{n}\,\ell_n'(\theta)$. Differentiating \eqref{eq:score_theta} twice, using $q_s' = q_s(1-q_s)$, gives $\ell'''(\theta, X, s) = -q_s(1-q_s)(1-2q_s)$, so $|\ell_n'''| \leq 1/4$. For every $h_n \to h$, Taylor's theorem therefore gives
  \[ \Lambda_n(h_n) = h_n \Delta_n + \frac{h_n^2}{2}\,\ell_n''(\theta) + O(n^{-1/2}). \]
  By \ref{proof:ii}, $\ell_n''(\theta) \to -\mathcal{J}(\theta \mid \gamma)$ almost surely, and since the score increments are bounded martingale differences, the martingale CLT \citep[Theorem~3.3(a)]{Brown_1971, Helland_1982} gives $\Delta_n \to \mathcal{N}\{0, \mathcal{J}(\theta \mid \gamma)\}$ in distribution. Hence
  \[ \Lambda_n(h_n) = h \Delta_n - \frac{h^2}{2}\,\mathcal{J}(\theta \mid \gamma) + o_P(1), \]
  which is Locally Asymptotically Normal (LAN) at $\theta$ \citep[Definition~7.14]{vanderVaart_1998}. For $g \in \R$, the alternative $p + g/\sqrt{n}$ has log-odds $\theta + h_n/\sqrt{n}$ with $h_n = \sqrt{n}\{\operatorname{logit}(p + g/\sqrt{n}) - \operatorname{logit}(p)\} \to g/\{p(1-p)\}$, since $\operatorname{logit}'(p) = 1/\{p(1-p)\}$. So the model is LAN in $p$ with central sequence $\Delta_n/\{p(1-p)\}$ and information $\mathcal{I}(p \mid \gamma) = \mathcal{J}(\theta \mid \gamma)/\{p(1-p)\}^2$.
  The proof of Theorem~1 of \citet{Christensen_2026} shows $\sqrt{n}(\hat{\theta}_n - \theta) = \mathcal{J}(\theta \mid \gamma)^{-1}\Delta_n + o_P(1)$, so by the delta method $\sqrt{n}(\hat{p}_n - p) = p(1-p)\,\mathcal{J}(\theta \mid \gamma)^{-1}\Delta_n + o_P(1)$. Under $p$, the pair $\{\sqrt{n}(\hat{p}_n - p), \Lambda_n(h_n)\}$ is thus asymptotically bivariate normal, and the covariance of its limit is $p(1-p)\,\mathcal{J}(\theta \mid \gamma)^{-1} \cdot h\,\mathcal{J}(\theta \mid \gamma) = g$. By Le Cam's third lemma \citep[Example~6.7]{LeCam_1960, vanderVaart_1998}, under $p + g/\sqrt{n}$,
  \[ \sqrt{n}\left(\hat{p}_n - p - \frac{g}{\sqrt{n}}\right) \xrightarrow[n\to\infty]{d} \mathcal{N}\left\{0, \mathcal{I}(p \mid \gamma)^{-1}\right\}. \]
  The limit does not depend on $g$, so $\hat{p}_n$ is regular. By the convolution theorem of \citet{Hajek_1970}, no regular estimator of $p$ has asymptotic variance smaller than $\mathcal{I}(p \mid \gamma)^{-1}$, and $\hat{p}_n$ attains this bound.
\end{proof}

\section{Proofs and technical results for Section~\ref{sec:superinformation}}

Throughout this section, $S \sim \pi$. By Proposition~\ref{prop:truncated_stationary}\ref{item:prop3_ii}, which we prove later in Section~\ref{sec:truncation}, $S$ has finite moments of all orders under $\pi$, and all expectations below are finite.

\begin{proof}[Proof of Theorem~\ref{thm:variance_decomposition}]
  Recall $S_i = S_{i-1} + Q_i$ with $Q_i = 1 - 2X_i$, and $E[X_i \mid S_{i-1}] = q_{S_{i-1}}$. By stationarity,
  \begin{equation*}
    0 = E[S_i - S_{i-1}] = E[1 - 2X_i] = 1 - 2E[q_S],
  \end{equation*}
  so $E[q_S] = 1/2$. Since $q(1-q) = 1/4 - (q-1/2)^2$ for all $q \in \R$,
  \begin{equation*}
    \mathcal{J}(\theta\mid\gamma) = E[q_S(1-q_S)] = \frac14 - E\left[\left(q_S - \frac12\right)^2\right] = \frac14 - \operatorname{var}(q_S),
  \end{equation*}
  concluding the proof of statement (i). At independence, every trial has success probability $p$, so $\mathcal{J}(\theta\mid 1) = p(1-p) = 1/4 - (p-1/2)^2$. Hence, $\mathcal{J}(\theta\mid\gamma) > \mathcal{J}(\theta\mid 1)$ if and only if $\operatorname{var}(q_S) < (p-1/2)^2$. By \eqref{eq:chain_rule}, the factor $\{p(1-p)\}^{-2}$ is the same regardless of whether inhibition is present, so the same holds for $\mathcal{I}(p\mid\gamma)$ and $\mathcal{I}(p\mid 1)$, concluding the proof of (ii).
\end{proof}

\begin{proof}[Proof of Corollary~\ref{cor:half_information}]
  At $p = 1/2$ (equivalently $\theta=0$) Theorem~\ref{thm:variance_decomposition} gives $\mathcal{J}(0\mid\gamma) = 1/4 - \operatorname{var}(q_S) < 1/4 = \mathcal{J}(0\mid 1).$
  Here $\operatorname{var}(q_S) > 0$, since $s \mapsto q_s$ is strictly increasing for $\gamma < 1$ and $\pi_s > 0$ for all $s \in \Z$, so $q_S$ is not constant. Finally, the claim for $\mathcal{I}(1/2\mid 1)$ follows from \eqref{eq:chain_rule} with $\{p(1-p)\}^{-2} = 16$.
\end{proof}

The proof of Theorem~\ref{thm:superinformation} rests on the following bound on the fluctuations of $q_S$ around $1/2$.

\begin{lemma}\label{lem:variance_bound}
  Let $p, \gamma \in (0,1)$, and define $Y := \theta - S\log\gamma$ with $S \sim \pi$. Then
  \begin{equation}\label{eq:tanh_half}
    E [ Y \tanh(Y/2) ] = \frac{- \log \gamma}{2},
  \end{equation}
  and consequently $\operatorname{var}(q_S) < \tanh^2(b)/4 < -\log\gamma/16$, where $b > 0$ is the unique solution to $b\tanh b = -\log\gamma/4$.
\end{lemma}

\begin{proof}[Proof of Lemma~\ref{lem:variance_bound}]
  By \eqref{eq:logodds},
  \begin{equation}\label{eq:tanh}
    q_S = \operatorname{logistic}(Y); \quad 2q_S - 1 = \tanh (Y/2),
  \end{equation}
  where the second identity follows from $2\operatorname{logistic}(x) - 1 = (e^x - 1)/(e^x + 1) = \tanh(x/2)$ for $x \in \R$. By Theorem~\ref{thm:variance_decomposition}, $E[q_S] = 1/2$, or equivalently $E[\tanh(Y/2)] = 0$.

  Next, recall $S_i = S_{i-1} + Q_i$ with $Q_i = 1 - 2X_i \in \{-1, 1\}$, so $Q_i^2 = 1$. By stationarity, $E[S_i^2] = E[S_{i-1}^2]$ and so
  \begin{align*}
    0 &= E[S_i^2 - S_{i-1}^2] = E [2 S_{i-1} Q_i + Q_i^2] = 2E[S_{i-1} Q_i] + 1 \\
    &= 2E \bigl[ E[ Q_i \mid S_{i-1}] S_{i-1} \bigr] + 1 = 2E[S_{i-1}\{1 - 2q_{S_{i-1}}\}] + 1.
  \end{align*}
  Since $S = (Y-\theta)/(-\log\gamma)$ expression \eqref{eq:tanh} gives
  \begin{equation*}
    \frac12 = E [S\{2q_S - 1\}] = E \left[ \frac{Y - \theta}{-\log \gamma} \tanh(Y/2) \right],
  \end{equation*}
  and \eqref{eq:tanh_half} follows from $E[\tanh(Y/2)] = 0$. 
  
  The bound on the variance can be shown as follows. Let $T = \tanh(Y/2) = 2q_S - 1$, so that $\operatorname{var}(q_S) = E[T^2]/4$ since $E[q_S] = 1/2$. Using \eqref{eq:tanh_half}, we can write $E[|T|\operatorname{artanh}|T|] = -\log \gamma / 4$, since $T$ and $Y$ have the same sign. The function $x \mapsto \sqrt{x}\operatorname{artanh}\sqrt{x}$ is strictly convex on $[0,1)$ (this can be seen by noticing this can be written as a power series with positive coefficients). Applying Jensen's inequality to $T^2$ then yields
  \[ \sqrt{E[T^2]} \operatorname{artanh}\sqrt{E[T^2]} < E[\sqrt{T^2}\operatorname{artanh}\sqrt{T^2}]=- \log \gamma / 4. \]
  The inequality is strict as $T^2$ is not almost surely constant, since $|Y|$ takes infinitely many values and $\pi_s > 0$ for all $s \in \Z$. Define $b$ to be the solution of $b \tanh b = - \log \gamma /4$, which exists and is unique since $b \tanh b$ increases continuously from $0$ to $\infty$ on $[0, \infty)$. Then, $\sqrt{E[T^2]} < \tanh b$, and thus $\operatorname{var}(q_S) < \tanh^2 b / 4$. Lastly, $\tanh b \leq b$ gives $\tanh^2 b \leq b \tanh b$, so $\operatorname{var}(q_S) < -\log \gamma / 16$. 
\end{proof}

\begin{proof}[Proof of Theorem~\ref{thm:superinformation}]
  Let $p \neq 1/2$. By Theorem~\ref{thm:variance_decomposition}, superinformation occurs if and only if $\operatorname{var}(q_S) < (p-1/2)^2$. 
  As in Lemma~\ref{lem:variance_bound}, let $Y = \theta - S \log \gamma$ and $T = \tanh(Y/2)$. Note that since $p = e^\theta / (1 + e^\theta)$, 
  \[ \tanh\left(\frac{\theta}{2}\right) = \frac{e^\theta - 1}{e^\theta + 1} = 2p - 1. \]
  Thus, the superinformation condition above is equivalent to 
  \begin{equation}\label{eq:tanh_superinfo}
    \frac14 E\left[\tanh^2 \left(\frac{Y}{2}\right) \right] < \left( p - \frac12 \right)^2 \quad \Leftrightarrow \quad E[T^2] < \tanh^2\left(\frac{\theta}{2}\right).
  \end{equation}
  For $\gamma \geq \overline{\gamma} = \{(1-p)/p\}^{2(2p-1)} = \exp\{-2\theta(2p-1)\}$, 
  \[ - \frac{\log \gamma}{4} \leq (2p-1) \frac{\theta}{2} = \frac{|\theta|}{2} \tanh \left(\frac{|\theta|}{2}\right). \]
  As in Lemma~\ref{lem:variance_bound}, let $b$ be the unique solution of $b \tanh b = -\log \gamma / 4$. Then, since $b \mapsto b \tanh b$ is increasing on $(0, \infty)$, $b$ satisfies $b \leq |\theta/2|$. So, 
  \[ E[T^2] < \tanh^2 b \leq \tanh^2 \left( \frac{|\theta|}{2} \right), \]
  and thus superinformation holds by \eqref{eq:tanh_superinfo}. 
  For the limit, Lemma~\ref{lem:variance_bound} gives $0 \leq \operatorname{var}(q_S) \leq -\log\gamma/16 \to 0$ as $\gamma \uparrow 1$. Hence, $\mathcal{J}(\theta\mid\gamma) \to 1/4$ by Theorem~\ref{thm:variance_decomposition}, and $\mathcal{I}(p\mid\gamma) \to 1/\{4p^2(1-p)^2\}$ by \eqref{eq:chain_rule}.
\end{proof}

\section{Additional discussion of Theorem~\ref{thm:superinformation}}\label{sec:theorem_discussion}
In this section we provide additional detail on the superinformation transition point $\gamma^*$ and the behavior of the Fisher information around that point.

\begin{lemma}\label{lem:gamma_star_lowerbound}
  Let $p \in (0,1)\backslash\{1/2\}$. Define $\underline{\gamma} = \exp(-2|\theta|)$. For $\gamma \in (0, \underline{\gamma}]$ superinformation does not hold, i.e. 
  $\mathcal{I}(p \mid \gamma) < \mathcal{I}(p \mid 1)$.
\end{lemma}

\begin{proof}
  For $\gamma \leq \underline{\gamma}$, we have $-\log \gamma \geq 2 |\theta|$. Equivalently, $|s^*| \leq 1/2$. Lemma~\ref{lem:shift} gives 
  \[ q_s = \operatorname{logistic}(\theta - s \log \gamma) = \frac{1}{1 + \gamma^{s - s^*}}.\]
  Thus, $2q_s - 1 = \tanh\{-(s-s^*) \log \gamma / 2\}$. So, $|q_s - 1/2|$ is strictly increasing in $|s -s^*|$, since $\tanh$ is odd and strictly increasing and $-\log\gamma > 0$. For $s \in \Z \backslash \{0\}$, 
  \[ |s - s^*| \geq |s| - |s^*| \geq \tfrac12 \geq |s^*|. \]
  So, $|q_s - 1/2| \geq |q_0 - 1/2| = |p - 1/2|$, strictly for $|s| \geq 2$, and since $\pi_s > 0$ for all $s \in \Z$, 
  \[ \operatorname{var}(q_S) = E\left[\left(q_S - \tfrac12\right)^2\right] > \left(p - \tfrac12\right)^2, \]
  and superinformation does not hold by Theorem~\ref{thm:variance_decomposition}.
\end{proof}

This lemma implies that when the integer closest to $s^*$ is $0$, superinformation cannot hold. Since $s^*$ is by definition the state for which the trial is a fair coin flip, this means that when $\gamma \leq \underline{\gamma}$, no trial is more informative than the first, whose success probability $p$ is that of every trial at independence. For superinformation to hold, the chain needs to reach states that are ``fairer'' than the start, which requires $|s^*| > 1/2$. 

Define the crossover point for superinformation as 
\[\gamma^* := \inf\{ \gamma' \in (0,1) \colon \operatorname{var}(q_S) < (p -1/2)^2 \; \forall \gamma \in (\gamma', 1)\}.\]
By Theorem~\ref{thm:superinformation}, $\gamma^* \leq \overline{\gamma}$, and by continuity $\operatorname{var}(q_S) = (p - 1/2)^2$ at $\gamma^*$. So, by definition, superinformation holds on $(\gamma^*, 1)$, yet it is unclear that this crossover is unique. In addition, Lemma~\ref{lem:gamma_star_lowerbound} implies that $\gamma^* \geq \underline{\gamma}$. 

Numerical experiments show that within $[\underline{\gamma}, \overline{\gamma}]$, the crossover appears to be unique. Due to symmetry, we can take $p > 1/2$. We compute $\operatorname{var}(q_S)$ from the stationary weights in Proposition~\ref{prop:stationary_distribution} on a grid of $p \in [0.501, 0.9999]$ and, for each $p$, on a grid of $\gamma \in [\underline{\gamma}, \overline{\gamma}]$. In every case, $\operatorname{var}(q_S)$ is decreasing in $\gamma$ on this interval.

\begin{figure}[t]
  \centering
  \begin{subfigure}[ht]{0.49\textwidth}
    \centering
    \includegraphics[width=\textwidth]{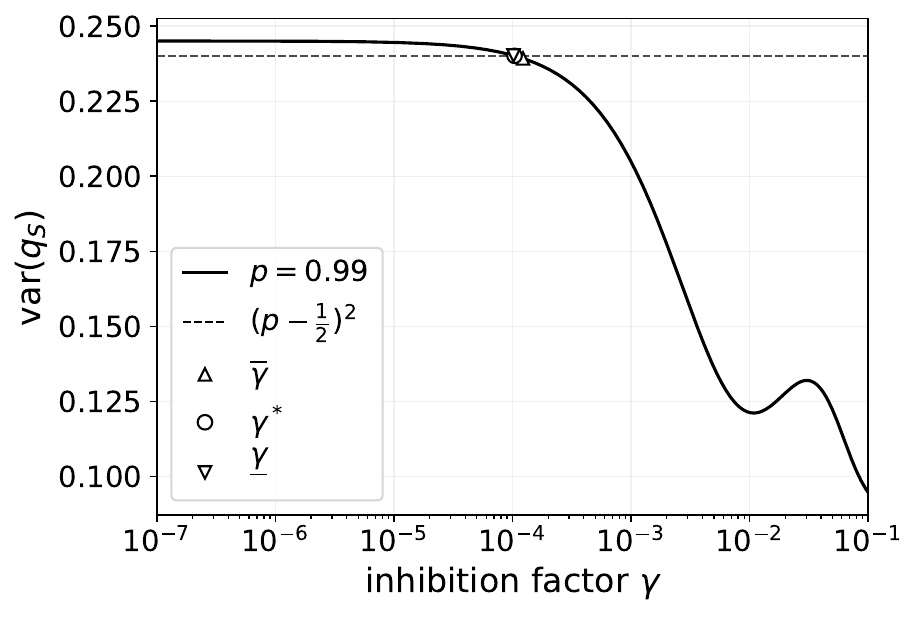}
    \caption{}
    \label{fig:qs_variance}
  \end{subfigure}
  \begin{subfigure}[ht]{0.49\textwidth}
    \centering
    \includegraphics[width=\textwidth]{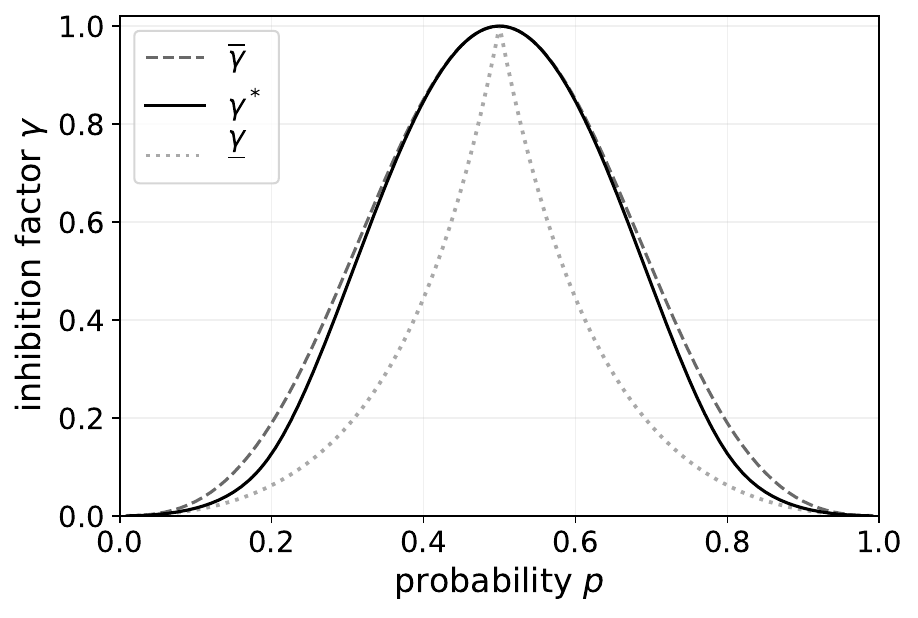}
    \caption{}
    \label{fig:gamma_star}
  \end{subfigure}
  \caption{(\subref{fig:qs_variance}) Variance of $q_S$ at stationarity for $p=0.99$ and small values of $\gamma$, illustrating that the variance is non-monotonic. Note that for this choice of $p$, the bounds nearly coincide with $\gamma^*$. (\subref{fig:gamma_star}) Comparison of crossover point $\gamma^*$, computed numerically, with the bounds obtained in Theorem~\ref{thm:superinformation} and Lemma~\ref{lem:gamma_star_lowerbound}. All three lie in $(0, 1)$ when $p \neq 1/2$, and equal $1$ when $p=1/2$.}
\end{figure}

Showing uniqueness analytically is challenging, as in general $\operatorname{var}(q_S)$ is not monotonically decreasing in $\gamma$: for $p = 0.99$, it increases from $0.121$ at $\gamma = 0.011$ to $0.132$ at $\gamma = 0.03$. This is a lattice effect, which is illustrated by Fig.~\ref{fig:qs_variance}. Under strong inhibition, $\pi$ concentrates on two or three neighbouring states. If $s^*$ is an integer, one of these states has $q_s = 1/2$ and $\operatorname{var}(q_S)$ is small; if $s^*$ is exactly between two integers, no state satisfies this and $\operatorname{var}(q_S)$ is larger. For fixed $p$, $s^* = \theta/\log\gamma$ shifts as $\gamma$ varies; for $p = 0.99$, it moves from $-1.02$ to $-1.31$ between $\gamma = 0.011$ and $\gamma = 0.03$. However, numerics show the non-monotonicity described above occurs only for $p > 0.975$, and only at values $\gamma > \overline{\gamma}$, where superinformation holds by Theorem~\ref{thm:superinformation}; for $p = 0.99$, for instance, $\overline{\gamma} \approx 1.2 \times 10^{-4}$. Figure~\ref{fig:gamma_star} compares $\gamma^*$ with the bounds $\underline{\gamma}$ and $\overline{\gamma}$.

\section{Computing the Fisher information}\label{sec:truncation}

Since the normalizing constant $Z=\sum_{s\in\mathbb{Z}} \eta_s$ defining $\pi$ has no closed form, the information $\mathcal{I}(p\mid\gamma)$ must either be computed numerically or approximated appropriately. Truncating the sums over $s$ is the standard way to do this for up-and-down designs. For instance, \citet{Kershaw_1985} truncates to $40$ levels on either side of the median, without however quantifying the error incurred. Theorem~\ref{thm:fisher_bound} establishes the asymptotic limit of the Fisher information as $n\to\infty$, and characterizes the error by approximating this limit by a truncation, showing it decays super-exponentially in the truncation index $K$. Define the normalized $n$-sample Fisher information for $p$ given $\gamma$ as
\begin{equation*}
    \mathcal{I}_n(p \mid \gamma):= -E\{\ell_n''(p)\} = \frac{1}{n} \sum_{i=1}^n E\{I_{S_{i-1}}(p \mid \gamma)\},
\end{equation*}
where the second equality follows from the conditional information identity preceding \eqref{eq:statewise_info}. For $K\in\N$ define also the approximation of $\mathcal{I}(p\mid\gamma)$ by
\begin{equation*}
  \mathcal{I}^{(K)}(p \mid \gamma) := \frac{1}{\sum_{|s| \leq K} \eta_s} \sum_{|s| \leq K} \eta_s I_s(p \mid \gamma).
\end{equation*} 

The following proposition provides the groundwork for the approximation of $\mathcal{I}(p \mid \gamma)$ by truncating the stationary distribution of the Markov chain $(S_i)_{i \in \N_0}$, as well as explicitly defining an index of truncation $K(p, \gamma)$. This index depends on $\log\{(1-p)/p\}$ and $\log \gamma$, and it is large when $\gamma$ is close to $1$ and $p$ is far from $1/2$.

\begin{proposition}\label{prop:truncated_stationary}
  Define for $p, \gamma \in (0, 1)$
  \begin{equation*}
    K(p,\gamma) := \lceil 4|s^*| \rceil + 2 \geq 2,
  \end{equation*}
  where $s^* = \log_\gamma\{p/(1-p)\}$ as before, and define $c := -\log \gamma/4 > 0$. Then, for $K\geq K(p,\gamma)$ we have
  \begin{enumerate}[(i)]
    \item \label{item:prop3_i} $\eta_s \leq e^{-cs^2}$ for $|s| \geq K$,
    \item \label{item:prop3_ii} $\sum_{|s|>K} \eta_s \leq \frac{1}{cK} e^{-cK^2}$.
  \end{enumerate}
\end{proposition}

\begin{proof}
  Recall that $\gamma^{s^*} = p/(1-p)$, so that $\{(1-p)/p\}^s = \gamma^{-ss^*}$. Since $p + (1-p)\gamma^s \leq 1$ when $s \geq 0$, and $\leq \gamma^s$ when $s < 0$, we can write
  \[ \eta_s \leq \gamma^{-ss^* + s(s-1)/2 + \min\{s, 0\}}. \]
  Next, note $s(s-1)/2 + \min\{s, 0\} = (s^2 - |s|)/2$. Then, 
  \[ \eta_s \leq \gamma^{(s^2 - 2ss^* - |s|)/2}. \]
  The exponent is a difference between a quadratic term in $s$ and linear terms. We can use the quadratic term to absorb the linear terms by requiring that 
  \begin{align*}
    (s^2 - 2ss^* - |s|)/2 \geq s^2/4 \quad \Leftrightarrow \quad s^2 \geq 4ss^* + 2|s| \quad \Leftrightarrow \quad |s| \geq 2 + 4\operatorname{sign}(s)s^*,
  \end{align*}
  as then $\eta_s \leq \gamma^{s^2/4} = e^{-cs^2}$. The right side of the inequality above equals $2 + 4|s^*|$ when $s$ has the same sign as $s^*$. So, the requirement on the exponent holds for all $|s| \geq K$ if and only if $K \geq 4|s^*| + 2$, and the smallest such integer $K$ is given by $K(p, \gamma)$, proving \ref{item:prop3_i}.

  To prove \ref{item:prop3_ii}, apply \ref{item:prop3_i} and use the fact that $t 
  \mapsto e^{-ct^2}$ is decreasing on $[0, \infty)$:
  \[ \sum_{|s| > K} \eta_s \leq 2 \sum_{s = K+1}^\infty e^{-cs^2} \leq 2\int_K^\infty e^{-ct^2} \d t \leq \frac{2}{K} \int_K^\infty t e^{-ct^2} \d t = \frac{1}{cK} e^{-cK^2},\]
  which concludes the proof.
\end{proof}

The following theorem, which is proven using Proposition~\ref{prop:truncated_stationary}, provides an accurate approximation to $\mathcal{I}(p \mid \gamma)$, and hence to the asymptotic variance of the MLE in Theorem~\ref{thm:asymptotic_normality}. The resulting numerical investigation motivates the theoretical analysis explaining the crossover observed in Fig.~\ref{fig:mle_variance}.

\begin{theorem}\label{thm:fisher_bound}
Let $p, \gamma \in (0,1)$. Then
\begin{enumerate}
\item[(i)] $\lim_{n\to\infty} \mathcal{I}_n(p \mid \gamma)=\mathcal{I}(p \mid \gamma)$.
\item[(ii)] Let $K\geq K(p,\gamma)$, where $K(p,\gamma)$ is given in Proposition~\ref{prop:truncated_stationary}. Then
\begin{equation*}
\left|\mathcal{I}(p \mid \gamma) - \mathcal{I}^{(K)}(p \mid \gamma)\right| \leq \frac{2 I_{s^*}(p \mid \gamma)}{cK} e^{-cK^2}=\frac{1}{2p^2(1-p)^2}\frac{1}{cK} e^{-cK^2},
\end{equation*}
with $c = -\log \gamma/4 > 0$ and $s^* = \log_\gamma\{p/(1-p)\}$ as in Section~\ref{sec:MLE}.
\end{enumerate}
\end{theorem}

\begin{proof}[Proof of Theorem \ref{thm:fisher_bound}] 
  We begin by showing (i). By \eqref{eq:statewise_info}, $I_s(p \mid \gamma) = q_s(1-q_s)/\{p(1-p)\}^2$, and $q_s(1-q_s) \leq 1/4$, with equality if and only if $q_s = 1/2$, that is, $s = s^*$. Hence,
  \[ 0 < I_s(p \mid \gamma) \leq I_{s^*}(p \mid \gamma) = \frac{1}{4p^2(1-p)^2} \quad (s \in \Z). \]
  Note that here we extend $I_s(p \mid \gamma)$ for $s \in \R$, simply by using its definition~\eqref{eq:statewise_info}. By Lemma~\ref{lem:ergodic} we know $n^{-1}\sum_{i=1}^n I_{S_{i-1}}(p \mid \gamma) \to \mathcal{I}(p \mid \gamma)$ almost surely. Since the terms are bounded by $I_{s^*}(p \mid \gamma)$, dominated convergence implies that the same holds for the expectations, that is, $\mathcal{I}_n(p \mid \gamma) \to \mathcal{I}(p \mid \gamma)$, concluding the proof of (i) in the theorem.

  Finally, it remains to prove (ii), showing the stationary version of the Fisher information $\mathcal{I}(p \mid \gamma)$ can be approximated as claimed. Define
  \[ T_K := \sum_{|s| \leq K} \eta_s I_s(p \mid \gamma), \quad R_K := \sum_{|s|>K}\eta_s I_s(p \mid \gamma), \quad Z_K := \sum_{|s|\leq K}\eta_s, \text{ and}\quad \xi_K := \sum_{|s|>K}\eta_s, \]
  so that
  \[ \mathcal{I}(p \mid \gamma) = \frac{T_K + R_K}{Z_K + \xi_K}, \quad \mathcal{I}^{(K)}(p \mid \gamma) = \frac{T_K}{Z_K}. \]
  Since $0 \leq I_{s}(p \mid \gamma) \leq I_{s^*}(p \mid \gamma)$ for all $s \in \Z$,
  \[ 0 \leq T_K \leq I_{s^*}(p \mid \gamma) Z_K, \quad 0 \leq R_K \leq I_{s^*}(p \mid \gamma) \xi_K, \]
  using the definitions of $Z_K$ and $\xi_K$. Therefore,
  \begin{align*}
    |\mathcal{I}(p \mid \gamma) - \mathcal{I}^{(K)}(p \mid \gamma)| &= \left| \frac{T_K + R_K}{Z_K + \xi_K} - \frac{T_K}{Z_K} \right| = \left| \frac{Z_K R_K - T_K \xi_K}{Z_K(Z_K + \xi_K)} \right| \\
    &\leq \frac{Z_K R_K + T_K \xi_K}{Z_K (Z_K + \xi_K)} = \frac{R_K}{Z_K + \xi_K} + \frac{T_K \xi_K}{Z_K(Z_K + \xi_K)} \\
    &\leq I_{s^*}(p \mid \gamma) \frac{\xi_K}{Z_K + \xi_K} + I_{s^*}(p \mid \gamma) \frac{\xi_K}{Z_K + \xi_K} \leq 2 I_{s^*}(p \mid \gamma) \xi_K.
  \end{align*}
  Here, we use $Z_K + \xi_K = Z \geq \eta_0 = 1$. Proposition~\ref{prop:truncated_stationary} provides the bound on the remainder term $\xi_K$, concluding the proof of the theorem.
\end{proof}

\newpage
\bibliographystyle{neutral}
\bibliography{biblio}

\end{document}